\documentclass[11pt,a4paper,reqno]{amsart}
\usepackage[T1]{fontenc}
\usepackage{lmodern}
\usepackage[hmargin=21mm,top=21mm,bottom=21mm,headsep=6mm]{geometry}
\usepackage{amsmath,amssymb,amsthm}
\usepackage[expansion=false]{microtype}
\usepackage[hidelinks]{hyperref}
\hypersetup{
  pdftitle={West Decomposition and Square-Summable Eigenvalues},
  pdfauthor={Zakariae Aznay, Fadil Chabbabi, Hassan Zariouh},
  pdfsubject={Spectral perturbations of operators on complex Banach spaces},
  pdfkeywords={Riesz operator, West decomposition, square-summable eigenvalues,
    compact perturbation, approximable operator, quasinilpotent operator}
}

\newtheorem{theorem}{Theorem}
\newtheorem{corollary}[theorem]{Corollary}
\newtheorem{lemma}[theorem]{Lemma}

\newcommand{\J}{\mathcal J}
\newcommand{\I}{\mathcal I}
\newcommand{\T}{\mathcal T}
\newcommand{\A}{\mathcal A}
\newcommand{\B}{\mathcal B}
\newcommand{\F}{\mathcal F}
\newcommand{\K}{\mathcal K}
\newcommand{\Nuc}{\mathcal{N}}
\newcommand{\Q}{\mathcal Q}
\newcommand{\R}{\mathcal R}
\newcommand{\C}{\mathbb C}
\newcommand{\eps}{\varepsilon}
\newcommand{\Sone}{\mathcal S_1}
\newcommand{\Stwo}{\mathcal S_2}
\DeclareMathOperator{\dist}{dist}
\DeclareMathOperator{\tr}{tr}
\DeclareMathOperator{\acc}{acc}
\DeclareMathOperator{\rank}{rank}
\makeatletter
\renewcommand{\@settitle}{\begin{center}\LARGE\@title\end{center}}
\renewcommand{\@setauthors}{%
  \begingroup
  \centering
  \def\and{\qquad}%
  {\large\authors\par}%
  \small
  \def\author##1{}%
  \def\address##1##2{\par\smallskip ##2\par}%
  \def\email##1##2{\href{mailto:##2}{\texttt{##2}}\qquad}%
  \addresses\unskip\par
  \endgroup
  \global\let\addresses\@empty
}
\makeatother

\title[West decomposition and square-summable eigenvalues]
  {West Decomposition and Square-Summable Eigenvalues}
\author[Z. Aznay]{Zakariae Aznay$^{1}$}
\author[F. Chabbabi]{Fadil Chabbabi$^{1}$}
\address{$^{1}$Laboratory (A.F.N.L.A.), Department of Mathematics, Faculty of Sciences,\\
  Abdelmalek Essa\^adi University, T\'etouan, Morocco}
\email{aznay.zakariae@gmail.com}
\email{f.chabbabi@uae.ac.ma}
\author[H. Zariouh]{Hassan Zariouh$^{2}$}
\address{$^{2}$Department of Mathematics (CRMEFO), Laboratory (L. CS2A),\\
  Faculty of Science, Mohammed I University, 60000 Oujda, Morocco}
\email{h.zariouh@yahoo.fr}
\subjclass[2020]{Primary 47B06, 47A55. Secondary 47A10, 47B10, 46B28}
\keywords{Riesz operator, West decomposition, square-summable eigenvalues,
  compact perturbation, approximable operator, quasinilpotent operator}

\begin{document}
\begin{abstract}
We prove that a Riesz operator $T$ on a complex Banach space admits a West
decomposition if and only if some compact perturbation of $T$ has
square-summable eigenvalues. The analogous characterization holds for
approximable West decompositions, with approximable perturbations.
We also extend a theorem of Koliha and Poon from $\ell_1$ to $\ell_2$.
More precisely, if the sequence $\lambda(T)$ of nonzero eigenvalues of $T$,
counted with algebraic multiplicity, belongs to $\ell_2$, then for every
$\eps>0$ there exists a decomposition
\[
 T=K+Q,\qquad \lambda(K)=\lambda(T),\qquad
 \|K\|\le\|\lambda(T)\|_2+\eps,
\]
where $K$ is approximable and $Q$ is quasinilpotent.
We show that square summability is optimal among nonincreasing eigenvalue
majorants and that $\eps$ cannot in general be omitted,
even when $\lambda(T)\in\ell_p$ for every $p>0$.
\end{abstract}
\maketitle
\setlength{\parskip}{6pt plus 1pt minus 1pt}
\setlength{\abovedisplayskip}{8pt plus 2pt minus 2pt}
\setlength{\belowdisplayskip}{8pt plus 2pt minus 2pt}
\setlength{\abovedisplayshortskip}{3pt plus 1pt}
\setlength{\belowdisplayshortskip}{5pt plus 1pt minus 1pt}
\setlength{\jot}{4pt}

\section{Introduction and main results}

West \cite{West} proved that every Riesz operator on a complex Hilbert space
is the sum of a compact operator and a quasinilpotent operator
(see also \cite[p.~75]{MW}). On a Banach space a Riesz operator $T$ may
have no such decomposition even when $T^2$ is approximable
\cite[Theorem~1.1, p.~3]{AC}.

Unless otherwise stated, all Banach spaces are complex. We denote the dual of $X$ by $X^*$ and the identity on $X$ by $I_X$ or $I$.
We write $\B(X,Y)$ for the bounded linear operators from $X$ to $Y$ and
$\B(X)=\B(X,X)$. The finite-rank, approximable and compact operators on $X$
are denoted by $\F(X)$, $\A(X)=\overline{\F(X)}^{\,\|\cdot\|}$ and $\K(X)$,
respectively. For $S\in\B(X)$, write $\sigma(S)$ and $r(S)$ for the spectrum and spectral radius.
At an isolated spectral point $z$, let $P_z(S)$ be the spectral projection and
$m_S(z)=\rank P_z(S)$ the algebraic multiplicity, possibly infinite.
For $z\notin\sigma(S)$ set $P_z(S)=0$ and $m_S(z)=0$.

Let $\pi_X:\B(X)\to\B(X)/\K(X)$ be the quotient map. Write
\[
 \Q(X)=\{T:r(T)=0\},\qquad
 \R(X)=\{T:r(\pi_X(T))=0\}
\]
for the quasinilpotent and Riesz operators in $\B(X)$. In the zero algebra
we take the spectrum to be empty and the spectral radius to be zero.
A \emph{West decomposition} is a sum $T=K+Q$ with $K\in\K(X)$ and
$Q\in\Q(X)$. We call it \emph{approximable} if $K\in\A(X)$.
The summands need not commute. We write $[A,B]=AB-BA$.

For $T\in\R(X)$, each nonzero spectral point is an isolated eigenvalue
of finite algebraic multiplicity \cite[\S\,5.2.3.2, pp.~198--199]{Pietsch}.
We list these eigenvalues as $\lambda(T)=(\lambda_j(T))$ in nonincreasing
order of modulus, repeating each $z$ exactly $m_T(z)$ times. Equality of
eigenvalue lists always means equality up to order, with multiplicities.
In estimates we append zeros to finite lists.

Laurie and Radjavi \cite{LR} proved that $\sum_j j|\lambda_j(T)|<\infty$
suffices for a West decomposition with quasinilpotent commutator.
Koliha and Poon \cite[Theorem~4.13, p.~193]{KP} replaced this condition by
$\lambda(T)\in\ell_1$ and obtained $KQ,QK,[K,Q]\in\Q(X)$.
Their construction already gives $K\in\A(X)$, since the series in
\cite[(4.10), p.~192]{KP} converges in norm and has rank-one terms.

Theorem~\ref{west} proves the sufficiency of $\lambda(T)\in\ell_2$
announced by Aznay and Chabbabi \cite[p.~5]{AC}. Together with their
Theorem~1.2, this yields the exact condition on a universal nonincreasing
majorant in Theorem~\ref{threshold}. For an individual operator,
Corollary~\ref{criterion} gives a criterion in terms of perturbations and
an infimum formula for the norm of the correction.

In \cite[(4.10)]{KP}, the cost of correcting diagonal entries $a_j$
separately is bounded by $\sum_j|a_j|$. Lemma~\ref{flag} corrects a finite
block by a single finite-rank operator of norm at most
$(\sum_{j=1}^d|a_j|^2)^{1/2}$. We first apply this estimate to the
problem of moving prescribed isolated eigenvalues.

Let $S\in\B(X)$ and suppose that $\sigma(S)$ contains a nonempty set $\Lambda$
of isolated spectral points of finite algebraic multiplicity. Put $\Sigma=\sigma(S)\setminus\Lambda$, which is compact.
List the points of $\Lambda$ as $(\nu_j)_{j\in J}$, each $\nu$ occurring
$m_S(\nu)$ times. Here $J=\{1,\ldots,d\}$ for some $d\ge1$ or $J=\mathbb N$.
Choose $\mu_j\in\C$ for each $j\in J$ and put $a_j=\nu_j-\mu_j$.
We allow $\mu_i\ne\mu_j$ even when $\nu_i=\nu_j$.

\begin{theorem}\label{move}
With the notation above, suppose $a=(a_j)_{j\in J}\in\ell_2(J)$.
For every $\eps>0$ there exists $K\in\A(X)$ such that
\begin{equation}\label{cost}
  \|K\|\le\|a\|_2+\eps,\qquad
  \lambda(K)=(a_j)_{j\in J,\,a_j\ne0}.
\end{equation}
Moreover,
\[
 \sigma(S-K)=\Sigma\cup\{\mu_j:j\in J\}.
\]
Every spectral point of $S-K$ outside $\Sigma$ is isolated and has finite
algebraic multiplicity. For $z\notin\Sigma$,
\[
 m_{S-K}(z)=\#\{j\in J:\mu_j=z\}.
\]
The commutator $[S,K]=SK-KS$ is quasinilpotent.
If only finitely many $a_j$ are nonzero, one can take $K\in\F(X)$ and $\eps=0$.
\end{theorem}

For $S=T\in\R(X)$ with $r(T)>0$ and $\lambda(T)\in\ell_2$, take
$\Lambda=\sigma(T)\setminus\{0\}$ and $\mu_j=0$ for all $j$.
Then $Q=T-K$ is quasinilpotent. The construction also determines the
nonzero eigenvalues of every polynomial in $K$ and $Q$ with zero constant term.

\begin{theorem}\label{west}
Let $T\in\R(X)$ with $\lambda(T)\in\ell_2$.
For every $\eps>0$ there exist $K\in\A(X)$ and $Q\in\Q(X)$ such that
\begin{equation}\label{westbound}
 T=K+Q,\qquad \lambda(K)=\lambda(T),\qquad
 \|K\|\le\|\lambda(T)\|_2+\eps.
\end{equation}
If $T$ has only finitely many nonzero eigenvalues, one can take $K\in\F(X)$ and $\eps=0$.

For every polynomial $p$ in two noncommuting variables with $p(0,0)=0$,
the operator $p(K,Q)$ is Riesz and
\[
 m_{p(K,Q)}(z)=\#\{j:p(\lambda_j(T),0)=z\}\qquad(z\ne0).
\]
In particular,
\[
 KQ,\ QK,\ [K,Q]\in\Q(X),\qquad
 \lambda(K+tQ)=\lambda(T)\quad(t\in\C).
\]
\end{theorem}

Theorem~\ref{sharp} shows that $\eps$ in \eqref{westbound} is necessary
in general. Among approximable West decompositions with
$\lambda(K)=\lambda(T)$, the infimum of $\|K\|$ can equal
$\|\lambda(T)\|_2$ without being attained.

Corollary~\ref{stamp} applies Theorem~\ref{move} to the West--Stampfli
decomposition by choosing the targets in the accumulation set of the spectrum.

\newpage
We next characterize the nonincreasing null sequences that guarantee a
West decomposition on every complex Banach space.

\begin{theorem}\label{threshold}
Let $a_1\ge a_2\ge\cdots\ge0$ and $a_j\to0$. The following are equivalent.
\begin{enumerate}
\item[\rm (i)] $a\in\ell_2$.
\item[\rm (ii)] On every complex Banach space, each Riesz operator $T$ with
$|\lambda_j(T)|\le a_j$ for all $j$ admits an approximable West decomposition.
\item[\rm (iii)] Every such operator admits a West decomposition.
\end{enumerate}
\end{theorem}

\begin{proof}
Theorem~\ref{west} gives (i) $\Rightarrow$ (ii), and (ii) $\Rightarrow$ (iii)
follows from $\A(X)\subseteq\K(X)$.

For (iii) $\Rightarrow$ (i), suppose that $a\notin\ell_2$.
Then $a_j>0$ for all $j$, since $a$ is nonincreasing.
By \cite[Theorem~1.2, p.~5]{AC}, there is a Riesz operator $T$ with
$0<\lambda_j(T)\le a_j$ for every $j$ and no West decomposition.
This contradicts~(iii).
\end{proof}

The equivalence also holds without assuming $a_j\to0$. Indeed, if
$\inf_j a_j=c>0$, then $c j^{-1/2}\le a_j$ for every $j$, and the null
sequence $(c j^{-1/2})$ fails~{\rm(i)} and hence~{\rm(iii)}.

\noindent\emph{Remark.} Let $(e_j)$ be the standard basis of $\ell_2$. Consider the compact diagonal operator $D$ given by
\[
 D(e_j)=j^{-1/2}e_j,\qquad j\ge1.
\]
Applying \cite[Theorem~1.1]{AC} with $p=2$ and $b_j=j^{-1/2}$ gives a
Riesz operator $T$ admitting no West decomposition such that
\[
 \lambda(T)=\lambda(D)=(j^{-1/2})_{j\ge1}.
\]
Since $D=D+0$ is a West decomposition, the list of nonzero eigenvalues
alone cannot determine West decomposability across Banach spaces. Since $(j^{-1/2})_{j\ge1}\in\ell_p$ for every $p>2$,
the exponent $2$ in Theorem~\ref{west} is optimal.

\section{Spectral perturbations and West decomposition}

An operator $A:E\to X$ is nuclear if it has a representation
\[
 A=\sum_j x_j\otimes f_j,\qquad
 (x_j\otimes f_j)(y)=f_j(y)x_j,\qquad
 \sum_j\|x_j\|\|f_j\|<\infty,\quad x_j\in X,\quad f_j\in E^*.
\]
The sum $\sum_j\|x_j\|\|f_j\|$ may depend on the representation.
Its infimum over all such representations depends only on $A$ and is called
the nuclear norm $\|A\|_{\Nuc}$.
We denote the space of nuclear operators by $\Nuc(E,X)$ and write
$\Nuc(X)=\Nuc(X,X)$. Every nuclear operator is approximable.

Grothendieck's theorem \cite[Chapter~II, \S\,6, Theorem~8, pp.~107--108]{Grothendieck}
with $p=1$ and $q=2$ gives, on taking the infimum over all nuclear
representations of $A$,
\[
             \|\lambda(A)\|_2\le\|A\|_{\Nuc}\qquad(A\in\Nuc(X)).
\]

For Hilbert spaces $H$ and $G$, let $\Sone(H,G)$ and $\Stwo(H,G)$ denote
the trace-class and Hilbert--Schmidt operators from $H$ to $G$. These are the compact
operators whose singular values belong to $\ell_1$ and $\ell_2$, respectively.
We omit $G$ when $G=H$ and denote the Hilbert--Schmidt norm by $\|\cdot\|_{\Stwo}$. We write $\tr$ for the trace and take inner products
linear in the first variable.

A \emph{flag} is a finite or infinite chain $0=E_0\subset E_1\subset\cdots$
in $X$ with $\dim E_j=j$. An operator $A$ has diagonal $(a_j)$ on this flag if
\[
                  (A-a_jI)(E_j)\subseteq E_{j-1}
\]
at every step $j$ of the flag. We write $J$ for the set of steps.
In particular, $A$ leaves every $E_j$ invariant. We do not require
$\bigcup_j E_j$ to be dense in $X$.

The finite-dimensional argument below uses the duality between extension
norms and nuclear norms from Johnson, K\"onig, Maurey and Retherford
\cite[Lemma~3.12, p.~377]{JKMR}. We apply the duality to the subspace of
upper triangular operators, where the diagonal gives the eigenvalue list
after zeros are removed.

\begin{lemma}\label{flag}
Let $(E_j)$ be a flag in $X$ with steps indexed by $J$, and let
$a=(a_j)_{j\in J}\in\ell_2(J)$. For every $\eps>0$ there exists
$K\in\A(X)$ such that
\[
 (K-a_jI)(E_j)\subseteq E_{j-1}\quad(j\in J),
 \qquad \|K\|\le\|a\|_2+\eps.
\]
Moreover, $K$ can be chosen as the norm limit of finite-rank operators
$K^{(m)}$ that preserve the flag. For each $m$, the range of $K^{(m)}$
is contained in some $E_{N_m}$.

If $a$ has finite support, one can take $K$ of finite rank with $\|K\|\le\|a\|_2$.
\end{lemma}

\begin{proof}
If $a=0$, take $K=K^{(m)}=0$ and $N_m=0$ for all $m$.
First suppose the flag ends at $E=E_d$, $d\ge1$.
Let $\iota:E\hookrightarrow X$ be the inclusion. We claim that
\begin{equation}\label{embed}
 \|\lambda(S)\|_2\le\|\iota S\|_{\Nuc}\qquad(S\in\B(E)).
\end{equation}
Take any nuclear representation
\[
 \iota S=\sum_k x_k\otimes f_k,\qquad x_k\in X,\quad f_k\in E^*.
\]
By the Hahn--Banach theorem, extend each $f_k$ to $\widetilde f_k\in X^*$ with
$\|\widetilde f_k\|=\|f_k\|$. The nuclear operator
$A=\sum_k x_k\otimes\widetilde f_k$ satisfies $A\iota=\iota S$.
Identifying $E$ with its image in $X$, we have, for $z\ne0$,
\[
 \ker\bigl((S-zI)^n\bigr)\subseteq\ker\bigl((A-zI)^n\bigr)\qquad(n\ge1),
\]
so $m_S(z)\le m_A(z)$ by taking $n$ large enough to obtain both
generalized eigenspaces. Grothendieck's estimate gives
\[
 \|\lambda(S)\|_2\le\|\lambda(A)\|_2\le\|A\|_{\Nuc}
 \le\sum_k\|x_k\|\|f_k\|.
\]
Taking the infimum over all nuclear representations of $\iota S$ proves \eqref{embed}.

Choose a basis $(e_j)_{j=1}^d$ of $E$ with $E_j=\operatorname{span}\{e_1,\ldots,e_j\}$
and let $(e_j^*)_{j=1}^d$ be its dual basis. Let $\mathcal U$ be the space of
upper triangular operators on $E$ in this basis. Define a linear functional
on $\{\iota S:S\in\mathcal U\}$ by
\[
 \varphi(\iota S)=\sum_{j=1}^d a_js_{jj},\qquad S=(s_{jk})\in\mathcal U.
\]
Since the eigenvalues of $S$ are its diagonal entries, Cauchy--Schwarz
and \eqref{embed} give
\[
 \begin{aligned}
 |\varphi(\iota S)|
 &\le\|a\|_2\Big(\sum_{j=1}^d|s_{jj}|^2\Big)^{1/2}\\
 &=\|a\|_2\|\lambda(S)\|_2\le\|a\|_2\|\iota S\|_{\Nuc}.
 \end{aligned}
\]
By Hahn--Banach, $\varphi$ extends to a functional $\Phi\in\Nuc(E,X)^*$
with $\|\Phi\|\le\|a\|_2$.

For each $x\in X$, the map $f\mapsto\Phi(x\otimes f)$ is linear on $E^*$ and
\[
 |\Phi(x\otimes f)|\le\|\Phi\|\,\|x\otimes f\|_{\Nuc}
 \le\|a\|_2\|x\|\|f\|.
\]
It therefore defines an element of $E^{**}$. Since $E$ is finite dimensional,
there is a unique $K(x)\in E$ such that
\[
 f(K(x))=\Phi(x\otimes f)\qquad(f\in E^*).
\]
This defines a linear operator $K:X\to E$ with
\[
 \|K(x)\|=\sup_{\|f\|\le1}|\Phi(x\otimes f)|\le\|a\|_2\|x\|.
\]
We regard $K$ as an operator on $X$ with range in $E$.
For $1\le j\le k\le d$, put $S_{jk}=e_j\otimes e_k^*\in\mathcal U$. Then
\[
 e_k^*(K(e_j))=\Phi(\iota S_{jk})=\varphi(\iota S_{jk})=a_j\delta_{jk}.
\]
Thus $K(e_j)-a_je_j\in E_{j-1}$. For $i<j$ we also have
$K(e_i)\in E_i\subseteq E_{j-1}$, proving the required inclusion on $E_j$.

For an infinite flag and a nonzero finitely supported $a$, let
$N=\max\{j:a_j\ne0\}$. Apply the finite case to the flag ending at $E_N$.
For $j>N$ we have $K(E_j)\subseteq E_N\subseteq E_{j-1}$.
In both finite-support cases take $K^{(m)}=K$ for every $m$.

Now suppose that $a$ has infinite support. Choose integers $0=N_0<N_1<\cdots$
such that
\[
 \Big(\sum_{j>N_m}|a_j|^2\Big)^{1/2}\le\eps 2^{-m}\qquad(m\ge1).
\]
For each $m\ge1$, define the sequence $a^{(m)}=(a_j^{(m)})_{j\ge1}$ by
\[
 a_j^{(m)}=
 \begin{cases}
 a_j,& N_{m-1}<j\le N_m,\\
 0,& \text{otherwise}.
 \end{cases}
\]
By the finite case, there exists
$K_m\in\F(X)$ with diagonal $a^{(m)}$ such that
\[
 K_m(X)\subseteq E_{N_m},\qquad \|K_m\|\le\|a^{(m)}\|_2.
\]
Consequently,
\[
 \begin{aligned}
 \sum_{m\ge1}\|K_m\|
 &\le\|a\|_2+\sum_{m\ge2}\Big(\sum_{j>N_{m-1}}|a_j|^2\Big)^{1/2}\\
 &\le\|a\|_2+\eps\sum_{m\ge2}2^{-(m-1)}=\|a\|_2+\eps.
 \end{aligned}
\]
Hence $K=\sum_{m\ge1}K_m$ belongs to $\A(X)$ and satisfies the required
norm estimate. The partial sums $K^{(m)}=\sum_{k=1}^m K_k$ preserve the
flag and satisfy $K^{(m)}(X)\subseteq E_{N_m}$.

Fix $j$ and choose $r$ such that $N_{r-1}<j\le N_r$. Then
$(K_r-a_jI)(E_j)\subseteq E_{j-1}$ and $K_k(E_j)\subseteq E_{j-1}$ for
$k\ne r$. Since $E_{j-1}$ is closed, $(K-a_jI)(E_j)\subseteq E_{j-1}$.
\end{proof}

Fix a flag $(E_j)$ in $X$ and let $\T$ be the closed unital subalgebra
of $\B(X)$ consisting of all operators that leave each $E_j$ invariant.
If the flag ends at $E_d$, set $E_n=E_d$ for $n>d$ when forming quotients.

For $A\in\T$, let $A_n$ denote the operator induced by $A$ on $X/E_n$, given by
\[
 A_n(x+E_n)=A(x)+E_n\qquad(x\in X).
\]
For each $n$, the map $A\mapsto A_n$ is a contractive homomorphism.
It follows that
\[
 \I=\{A\in\T:\|A_n\|\to0\}
\]
is a closed two-sided ideal of $\T$. Write $\dot A=A+\I$ in $\T/\I$.
We compute $\sigma(\dot A)$ in this quotient, with identity $\dot I$.
If the flag ends at $X$, the quotient is the zero algebra.

If $A\in\T$ and $A(X)\subseteq E_N$, then $A_n=0$ for all $n\ge N$.
Thus each approximant $K^{(m)}$ in Lemma~\ref{flag} belongs to $\I$.
Since $K^{(m)}\to K$ in norm, we have $K\in\I$. In particular,
$\dot K=0$, so $A-K$ and $A$ have the same image in $\T/\I$ for every $A\in\T$.

For an infinite flag and $A\in\I$, the spectral formula below follows
from Koliha and Poon \cite[Lemma~3.5, p.~184]{KP}. Indeed, $A_{j-1}$
acts on $E_j/E_{j-1}$ as multiplication by $b_j$, so
$|b_j|\le\|A_{j-1}\|\to0$.
For triangularizable Riesz operators, Drnov\v{s}ek and Kandi\'c
\cite[Theorem~3.10, p.~S144]{DK} identify diagonal and algebraic
multiplicities on a triangularizing chain. Here the flag need not be
maximal and $A$ need not be Riesz.

\begin{lemma}\label{count}
Let $A\in\T$ have diagonal $(b_j)_{j\in J}$ on the flag. Then
\[
             \sigma(A)=\sigma(\dot A)\cup\{b_j:j\in J\}.
\]
Each spectral point outside $\sigma(\dot A)$ is isolated and has finite
algebraic multiplicity. For every $z\notin\sigma(\dot A)$,
\[
                    m_A(z)=\#\{j:b_j=z\}.
\]
\end{lemma}

\begin{proof}
If some $E_n=X$, the result follows from finite-dimensional
triangularity, since $\sigma(\dot A)=\varnothing$. Assume henceforth
that every $E_n$ is proper.

Each $b_j$ is an eigenvalue of $A|_{E_j}$ and hence of $A$.
If $z\notin\sigma(A)$, then $zI-A$ maps each finite-dimensional space $E_j$
onto itself. Thus $(zI-A)^{-1}\in\T$, so $z\notin\sigma(\dot A)$.
This proves one inclusion.

Now fix $z\in\sigma(A)\setminus\sigma(\dot A)$ and choose $D\in\T$ with
$\dot D=(z\dot I-\dot A)^{-1}$. Since $(zI-A)D-I$ and $D(zI-A)-I$ belong to $\I$,
\[
 \|(zI-A_n)D_n-I\|\longrightarrow0,\qquad
 \|D_n(zI-A_n)-I\|\longrightarrow0.
\]
For all sufficiently large $n$, both products are invertible by the Neumann
series. Hence $zI-A_n$ has both a right and a left inverse, so
$z\notin\sigma(A_n)$.

Fix such an $n$ and put $B_n=A|_{E_n}$. By Koliha and Poon
\cite[Lemma~2.1, (2.1), p.~182]{KP},
\[
 \sigma(A)\subseteq\sigma(B_n)\cup\sigma(A_n),\qquad
 \sigma(B_n)=\{b_j:j\in J,\ j\le n\}.
\]
Thus $z=b_j$ for some $j\le n$, which proves the reverse inclusion.
Since $\sigma(B_n)$ is finite and $\sigma(A_n)$ is closed, $z$ is isolated
in $\sigma(A)$.

To compute its multiplicity, let $\pi_n:X\to X/E_n$ be the quotient map.
Choose a small circle about $z$ enclosing no other point of $\sigma(B_n)$
and no point of $\sigma(A_n)$. On this circle, the identities
$A|_{E_n}=B_n$ and $\pi_nA=A_n\pi_n$ give
\[
 (\zeta I-A)^{-1}|_{E_n}=(\zeta I-B_n)^{-1},\qquad
 \pi_n(\zeta I-A)^{-1}=(\zeta I-A_n)^{-1}\pi_n.
\]
Integrating counterclockwise and dividing by $2\pi i$
\cite[Chapter~III, \S\,6.4, (6.19)]{Kato}, we obtain
\[
 P_z(A)|_{E_n}=P_z(B_n),\qquad \pi_nP_z(A)=P_z(A_n)\pi_n=0.
\]
Hence $P_z(A)(X)\subseteq\ker \pi_n=E_n$. Since $P_z(A)$ is a projection,
$P_z(A)(X)=P_z(A)(E_n)=P_z(B_n)(E_n)$. Thus, for every sufficiently
large $n$, triangularity of $B_n$ gives
\[
 m_A(z)=\rank P_z(B_n)=\#\{j\in J:j\le n,\ b_j=z\}<\infty.
\]
Letting $n\to\infty$ gives the desired formula. If $z\notin\sigma(A)$,
both sides are zero.
\end{proof}

\begin{proof}[Proof of Theorem~\ref{move}]
Group equal values of $\nu_j$ together, applying the same permutation to the
$\mu_j$. For each $\nu\in\Lambda$, put $M_\nu=P_\nu(S)(X)$.
By spectral separation \cite[Chapter~III, Theorem~6.17 and \S\,6.5]{Kato},
\[
 \dim M_\nu=m_S(\nu)<\infty,\qquad \sigma(S|_{M_\nu})=\{\nu\}.
\]
Choose a basis of each $M_\nu$ in which $S|_{M_\nu}$ is upper triangular.
Since $P_\nu(S)P_\eta(S)=0$ for $\nu\ne\eta$, these bases together form
a linearly independent family $(e_j)_{j\in J}$. In the order chosen above,
\[
 E_j=\operatorname{span}\{e_1,\ldots,e_j\},\qquad
 (S-\nu_jI)(E_j)\subseteq E_{j-1}.
\]
Let $\T$ and $\I$ be the algebra and ideal associated with this flag.
We claim that
\begin{equation}\label{residual}
 \sigma(\dot S)=\Sigma.
\end{equation}
By Lemma~\ref{count},
\[
 \sigma(S)=\sigma(\dot S)\cup\Lambda,
 \qquad\text{so}\qquad
 \Sigma=\sigma(S)\setminus\Lambda\subseteq\sigma(\dot S).
\]

For the reverse inclusion, fix $\nu\in\Lambda$ and put $P=P_\nu(S)$.
Since
\[
 P(e_j)=
 \begin{cases}
 e_j,&\nu_j=\nu,\\
 0,&\nu_j\ne\nu,
 \end{cases}
 \qquad
 P(X)=\operatorname{span}\{e_j:\nu_j=\nu\},
\]
$P$ preserves the flag and $P(X)\subseteq E_d$ for $d=\max\{j:\nu_j=\nu\}$.
Thus $P\in\I$.

With respect to $X=P(X)\oplus\ker P$, we have
\[
 B:=\nu I-S+P=
 \begin{pmatrix}
 I_{P(X)}+N&0\\
 0&\nu I_{\ker P}-S|_{\ker P}
 \end{pmatrix},
 \qquad N=(\nu I-S)|_{P(X)}.
\]
Both diagonal blocks are invertible, since
\[
 N^{m_S(\nu)}=0,\qquad
 \sigma(S|_{\ker P})=\sigma(S)\setminus\{\nu\}.
\]
As $B$ is invertible and each $E_j$ is finite dimensional,
$B(E_j)=E_j$ for all $j$. Hence $B^{-1}\in\T$. Passing to the quotient gives
\[
 \nu\dot I-\dot S=\dot B,\qquad
 (\nu\dot I-\dot S)^{-1}=B^{-1}+\I.
\]
Thus $\sigma(\dot S)\cap\Lambda=\varnothing$, proving \eqref{residual}.

Apply Lemma~\ref{flag} to $a_j=\nu_j-\mu_j$. We obtain $K\in\A(X)\cap\I$ with
\[
 (K-a_jI)(E_j)\subseteq E_{j-1},\qquad \|K\|\le\|a\|_2+\eps.
\]
If $a$ has finite support, we may take $K$ of finite rank and $\eps=0$.
Since $\dot K=0$, Lemma~\ref{count} gives
\[
 m_K(z)=\#\{j\in J:a_j=z\}\qquad(z\ne0),
\]
which proves \eqref{cost}.

Put $R=S-K$. Since $\mu_j=\nu_j-a_j$,
\[
 (R-\mu_jI)(E_j)
 \subseteq (S-\nu_jI)(E_j)+(K-a_jI)(E_j)\subseteq E_{j-1}.
\]
Also, $\dot R=\dot S$, so $\sigma(\dot R)=\Sigma$ by \eqref{residual}.
Lemma~\ref{count} now gives
\[
 \sigma(R)=\Sigma\cup\{\mu_j:j\in J\},\qquad
 m_R(z)=\#\{j\in J:\mu_j=z\}\quad(z\notin\Sigma).
\]
In particular, each point of $\sigma(R)\setminus\Sigma$ is isolated and
has finite algebraic multiplicity.

Finally, $[S,K]\in\I$ since $K\in\I$ and $S\in\T$. On $E_j/E_{j-1}$,
the commutator acts as multiplication by $\nu_ja_j-a_j\nu_j=0$
(see also \cite[proof of Theorem~4.6, p.~189]{KP}). Thus Lemma~\ref{count} gives
$r([S,K])=0$.
\end{proof}

Koliha and Poon \cite[Theorem~4.12, pp.~191--192]{KP} consider infinitely
many isolated spectral points and assume that their distances to the
accumulation set are summable, counting multiplicities. Corollary~\ref{stamp}
allows square-summable distances and gives a norm estimate.

\begin{corollary}\label{stamp}
Let $S\in\B(X)$ have infinite spectrum and put $F=\acc\sigma(S)$,
the set of accumulation points of $\sigma(S)$. Suppose that all isolated
spectral points have finite algebraic multiplicity. List them as
$(\nu_j)_{j\in J}$ with multiplicities, allowing $J=\varnothing$.
Write $\dist(z,F)=\inf_{w\in F}|z-w|$. If
\[
 L=\Big(\sum_j\dist(\nu_j,F)^2\Big)^{1/2}<\infty,
\]
then for every $\eps>0$ there exists $K\in\A(X)$ such that
\[
 \sigma(S-K)=F,\qquad \|K\|\le L+\eps,\qquad [K,S-K]\in\Q(X).
\]
\end{corollary}

\begin{proof}
If $\sigma(S)=F$, take $K=0$. Otherwise $F$ is nonempty and compact
because $\sigma(S)$ is infinite and compact. Choose $\mu_j\in F$ with
$|\nu_j-\mu_j|=\dist(\nu_j,F)$. In Theorem~\ref{move} take
$\Lambda=\sigma(S)\setminus F$. Then $\Sigma=F$, $\|a\|_2=L$ and
\[
 \sigma(S-K)=F\cup\{\mu_j:j\in J\}=F,\qquad [K,S-K]=-[S,K]\in\Q(X).
 \qedhere
\]
\end{proof}

For West's Hilbert space construction, Murphy and West
\cite[Corollary~5 and Proposition~6, p.~77]{MW} showed that $Q$ belongs
to the radical of the closed algebra generated by $K,Q$ without adjoining
an identity, and that every element of this algebra is Riesz.
For the decomposition below, the flag gives the algebraic multiplicity of
each nonzero eigenvalue of $p(K,Q)$.

\begin{proof}[Proof of Theorem~\ref{west}]
If $r(T)=0$, take $K=0$ and $Q=T$. For $p(0,0)=0$, the spectral
mapping theorem gives $r(p(0,T))=0$. The eigenvalue lists are empty,
so all the conclusions follow in this case.

Now suppose $r(T)>0$. Take $S=T$, $\Lambda=\sigma(T)\setminus\{0\}$ and $\mu_j=0$ for every $j$.
Order eigenvalues of the same modulus so that equal values are consecutive. Let $K$ be the operator constructed in the proof of Theorem~\ref{move}.
Since $\Sigma\subseteq\{0\}$ and $a_j=\lambda_j(T)$,
\[
 \sigma(T-K)\subseteq\{0\},\qquad
 \lambda(K)=\lambda(T),\qquad \|K\|\le\|\lambda(T)\|_2+\eps.
\]
Thus $Q=T-K$ is quasinilpotent. For a finite list we may take $K$ of
finite rank and $\eps=0$.

Let $W=p(K,Q)$, where $p(0,0)=0$. Since $K$ is compact,
$\pi_X(W)=p(0,\pi_X(T))$. Spectral mapping gives $r(\pi_X(W))=0$,
so $W$ is Riesz. This argument works for any West decomposition.
The choice of flag is needed for the multiplicity formula.

On the flag of Theorem~\ref{move}, $K$ and $T$ have the same diagonal.
Thus $Q(E_j)\subseteq E_{j-1}$ and
\[
 (W-p(\lambda_j(T),0)I)(E_j)\subseteq E_{j-1}.
\]
Since $\dot K=0$, we have $\dot W=p(0,\dot T)$. By \eqref{residual},
$\sigma(\dot T)\subseteq\{0\}$, so $\sigma(\dot W)\subseteq\{0\}$.
Lemma~\ref{count} gives
\[
 m_W(z)=\#\{j:p(\lambda_j(T),0)=z\}\qquad(z\ne0).
\]
For $p(x,y)=xy$, $yx$ or $xy-yx$, we have $p(z,0)=0$ for every $z$.
Thus $KQ$, $QK$ and $[K,Q]$ are quasinilpotent. Taking $p(x,y)=x+ty$ gives $\lambda(K+tQ)=\lambda(T)$.
\end{proof}

For $T\in\R(X)$ and $\J=\A(X)$ or $\K(X)$, put
\[
 \delta_{\J}(T)=\inf\{\|K\|:K\in\J,\ T-K\in\Q(X)\}.
\]
We take $\inf\varnothing=+\infty$ and set $\|\lambda(S)\|_2=+\infty$
when $\lambda(S)\notin\ell_2$.

\begin{corollary}\label{criterion}
Let $T\in\R(X)$. For $\J=\A(X)$ or $\K(X)$,
\[
 \delta_{\J}(T)=\inf_{D\in\J}\bigl(\|D\|+\|\lambda(T+D)\|_2\bigr).
\]
In particular,
\[
 \begin{aligned}
 T\in\K(X)+\Q(X)&\iff\lambda(T+D)\in\ell_2\ \text{for some }D\in\K(X),\\
 T\in\A(X)+\Q(X)&\iff\lambda(T+D)\in\ell_2\ \text{for some }D\in\A(X).
 \end{aligned}
\]
\end{corollary}

\begin{proof}
For $D\in\J$, $T+D$ is Riesz since $\pi_X(T+D)=\pi_X(T)$.
It suffices for the upper bound to consider $D$ with
$\lambda(T+D)\in\ell_2$. For each $\eps>0$, Theorem~\ref{west} gives
\[
 T+D=A+Q,\qquad A\in\A(X),\quad Q\in\Q(X),\quad
 \|A\|\le\|\lambda(T+D)\|_2+\eps.
\]
Now $T=(A-D)+Q$ and $A-D\in\J$. Hence
\[
 \delta_{\J}(T)\le\|A-D\|\le\|D\|+\|\lambda(T+D)\|_2+\eps.
\]
Letting $\eps\downarrow0$ and taking the infimum over $D$ gives
\[
 \delta_{\J}(T)\le\inf_{D\in\J}\bigl(\|D\|+\|\lambda(T+D)\|_2\bigr).
\]
Conversely, if $K\in\J$ and $T-K\in\Q(X)$, take $D=-K$. Then
\[
 \inf_{D\in\J}\bigl(\|D\|+\|\lambda(T+D)\|_2\bigr)
 \le\|K\|+\|\lambda(T-K)\|_2=\|K\|.
\]
Taking the infimum over $K$ proves the equality. The two equivalences
follow by considering when the infima are finite.
\end{proof}

For $0<p<2$, both equivalences remain valid with $\ell_p$ in place of
$\ell_2$, by $\ell_p\subseteq\ell_2$ and the choice $D=-K$ in the proof.
For $p>2$, the example after Theorem~\ref{threshold} has
$\lambda(T)\in\ell_p$ and no West decomposition, so both equivalences
fail already for $D=0$ on the right-hand side.

\section{Sharpness of the norm estimate}

For $T\in\R(X)$ put
\[
 d_\lambda(T)=\inf\{\|K\|:K\in\A(X),\ T-K\in\Q(X),\ \lambda(K)=\lambda(T)\}.
\]
The definitions and Theorem~\ref{west} give
\[
 \delta_{\K(X)}(T)\le\delta_{\A(X)}(T)\le d_\lambda(T)\le\|\lambda(T)\|_2.
\]
We will show that $d_\lambda(T)$ can equal $\|\lambda(T)\|_2$ without
attainment. This proves sharpness in \eqref{westbound} under the constraint
$\lambda(K)=\lambda(T)$. The argument does not establish nonattainment
for either of the unconstrained infima $\delta_{\A(X)}(T)$ and $\delta_{\K(X)}(T)$.

A Banach space $E$ has the \emph{approximation property} (AP) if for every
compact set $C\subset E$ and every $\eps>0$ there exists $R\in\F(E)$ such that
$\sup_{x\in C}\|R(x)-x\|<\eps$.

For $1\le p\le\infty$, write $L^p=L^p([0,1])$ with Lebesgue measure. For $j\ge1$, let $r_j$ be the
$j$th Rademacher function and $r_j^*\in (L^1([0,1]))^*$ its coefficient functional,
\[
 r_j(t)=(-1)^{\lfloor 2^jt\rfloor},\qquad
 r_j^*(f)=\int_0^1 r_j(t)f(t)\,dt.
\]
The functions $r_j$ form an orthonormal system in $L^2$. A Banach space $E$ has \emph{cotype two} if there is a constant $C>0$ such that
for every finite family $x_1,\ldots,x_n\in E$,
\[
 \sum_{j=1}^n\|x_j\|^2\le C^2\int_0^1\Big\|\sum_{j=1}^n r_j(t)x_j\Big\|^2\,dt.
\]
For background on cotype two, see \cite[\S\,3]{Pisier}
and \cite[\S\,1, p.~6]{AC}.

\begin{theorem}\label{sharp}
There is a separable complex Banach space $X$ without the approximation
property such that both $X$ and $X^*$ have cotype two.
For every $0<\rho<1$ there is a noncompact Riesz operator $T$ on $X$ such that
\[
 \|T\|=1,\qquad r(T)=\rho,\qquad T^2\in\Nuc(X),\qquad
 \lambda(T)\in\bigcap_{p>0}\ell_p .
\]
The nonzero eigenvalues of $T$ are real and form an infinite list.
Moreover, $d_\lambda(T)=\|\lambda(T)\|_2=1$, but
\[
 K\in\A(X),\quad T-K\in\Q(X),\quad\lambda(K)=\lambda(T)
 \quad\Longrightarrow\quad \|K\|>1.
\]
\end{theorem}

We factor $T=UV$ with $VU$ Hilbert--Schmidt. We first derive a trace
identity for nuclear corrections and then construct a space on which it
applies to every approximable correction. All traces below are taken on
Hilbert spaces.

\begin{lemma}\label{trace}
Let $H$ be a complex Hilbert space and let $U:H\to X$ and $V:X\to H$
be bounded. Suppose that $B=VU\in\Stwo(H)$ and $K\in\Nuc(X)$.
If $UV-K\in\Q(X)$, then
\[
 2\tr(VKU)=\tr(B^2)+\sum_j\lambda_j(K)^2.
\]
\end{lemma}

\begin{proof}
By the ideal property and the identification of nuclear and trace-class
operators on a Hilbert space, $VKU\in\Nuc(H)=\Sone(H)$
\cite[Corollary~4.2, p.~59, and Theorem~6.1, p.~67]{Kubrusly}.
Choose a nuclear representation $K=\sum_j x_j\otimes f_j$, discarding
zero terms and padding a finite representation with zero pairs if needed.
Rescaling each nonzero term by replacing $(x_j,f_j)$ with
$(\alpha_jx_j,\alpha_j^{-1}f_j)$, where $\alpha_j=(\|f_j\|/\|x_j\|)^{1/2}$,
we may assume that
\[
 \sum_j\|x_j\|^2=\sum_j\|f_j\|^2=\sum_j\|x_j\|\|f_j\|<\infty.
\]
Define
\[
 L:\ell_2\to X,\quad L(c)=\sum_jc_jx_j,\qquad
 D:X\to\ell_2,\quad D(x)=(f_j(x))_j.
\]
Both maps are bounded by Cauchy--Schwarz and $K=LD$.
Using the standard basis $(e_j)$ of $\ell_2$, we obtain
\[
 \left\{
 \begin{aligned}
 \|VL\|_{\Stwo}^2
 &=\sum_j\|V(x_j)\|^2
 \le\|V\|^2\sum_j\|x_j\|^2,\\[3pt]
 \|DU\|_{\Stwo}^2
 &=\sum_j\|(DU)^*(e_j)\|^2=\sum_j\|f_j\circ U\|^2
 \le\|U\|^2\sum_j\|f_j\|^2,\\[3pt]
 \|DL\|_{\Stwo}^2
 &=\sum_{i,j}|f_i(x_j)|^2
 \le\Big(\sum_i\|f_i\|^2\Big)\Big(\sum_j\|x_j\|^2\Big).
 \end{aligned}
 \right.
\]

Let $G=H\oplus_2\ell_2$ be the Hilbert direct sum and put
\[
 A=\begin{pmatrix}U&L\end{pmatrix}:G\to X,\qquad
 C=\begin{pmatrix}V\\-D\end{pmatrix}:X\to G.
\]
Then
\[
 AC=UV-LD=UV-K,\qquad
 M:=CA=\begin{pmatrix}B&VL\\-DU&-DL\end{pmatrix}\in\Stwo(G).
\]
Since $M^{n+1}=C(AC)^nA$ and $r(AC)=0$, the spectral radius formula
gives $r(M)=0$. The principle of related operators
\cite[\S\,6.4.3.2, p.~396]{Pietsch} gives
$\lambda(DL)=\lambda(LD)=\lambda(K)$, including algebraic multiplicities.

Both $M^2$ and $(DL)^2$ are trace class. For $z\ne0$, the factors of
$(t^2-z^2)^n=(t-z)^n(t+z)^n$ are relatively prime. Hence
\[
 \ker\bigl(((DL)^2-z^2I)^n\bigr)
 =\ker\bigl((DL-zI)^n\bigr)\oplus\ker\bigl((DL+zI)^n\bigr).
\]
Thus $m_{(DL)^2}(z^2)=m_{DL}(z)+m_{DL}(-z)$.
If $G$ is nonseparable, the closed subspace
$\overline{\operatorname{ran}M+\operatorname{ran}M^*}$ is separable,
reduces $M$ and contains its range. On the orthogonal complement $M=0$.
Lidskii's theorem \cite[Corollary~4.3, p.~258]{Simon} therefore gives
\[
 \tr(M^2)=0,\qquad
 \tr((DL)^2)=\sum_j\lambda_j(DL)^2=\sum_j\lambda_j(K)^2.
\]
The products $(VL)(DU)$ and $(DU)(VL)$ are trace class and have equal
traces by cyclicity for Hilbert--Schmidt factors. Since $(VL)(DU)=VKU$,
the diagonal blocks of $M^2$ give
\[
 \begin{aligned}
 0=\tr(M^2)
 &=\tr(B^2)+\tr((DL)^2)-\tr((VL)(DU))-\tr((DU)(VL))\\
 &=\tr(B^2)+\sum_j\lambda_j(K)^2-2\tr(VKU).
 \end{aligned}\qedhere
\]
\end{proof}

We choose $X$ so that every approximable operator on $X$ is nuclear.
The first relation in \eqref{relations} determines the eigenvalues of $VU$.
The second yields a strict inequality for $|\tr(VSU)|$ when $S$ is
nonzero and compact and $VSU$ is trace class.

\begin{lemma}\label{space}
There exists a separable complex Banach space $X$ without the AP such that $X$ and $X^*$ have cotype two and $\A(X)=\Nuc(X)$.
Moreover, there are contractions $i_n:L^1([0,1])\to X$ and $q_m:X\to L^\infty([0,1])$
such that for $m,n\ge1$, $f\in L^1([0,1])$ and $x\in X$,
\begin{equation}\label{relations}
(q_m i_n)(f)=r_m^*(f)r_n,\qquad
 \limsup_{m\to\infty}\|q_m(x)\|_\infty\le\tfrac12\|x\|_X.
\end{equation}
\end{lemma}

\begin{proof}
We first work over $\mathbb R$. Put $E=\ell_1(L^1([0,1];\mathbb R))$.
This is a separable $L^1$-space and hence has cotype two.
By Pisier \cite[Theorem~3.2, p.~197]{Pisier}, $E$ embeds isometrically
into a separable space $Z$ satisfying condition~(a) of that theorem.
In particular, $Z$ and $Z^*$ have cotype two. Since $Z$ is infinite
dimensional, it fails the AP by \cite[Remark~3.6, p.~201]{Pisier}.

By \cite[Theorem~3.7, p.~202]{Pisier} there is a constant $C$ such that
$\|R\|_{\Nuc}\le C\|R\|$ for every $R\in\F(Z)$. A sequence of finite-rank
operators converging in operator norm is therefore Cauchy in nuclear norm.
Since $\Nuc(Z)$ is complete and $\|R\|\le\|R\|_{\Nuc}$, we get
$\A(Z)=\Nuc(Z)$ (see also \cite[Theorem~4.1, p.~472]{DJ}).
We identify $E$ with its image in $Z$.

Let $I_n:L^1([0,1];\mathbb R)\to E$ be the inclusion into the $n$th coordinate.
For $m\ge1$ and $f=(f_n)\in E$, put
\[
 q_m^0(f)=\sum_{n\ge1}r_m^*(f_n)r_n.
\]
The series converges absolutely in $L^\infty([0,1];\mathbb R)$, since
\[
 \sum_n\|r_m^*(f_n)r_n\|_\infty
 =\sum_n|r_m^*(f_n)|
 \le\sum_n\|f_n\|_1=\|f\|_E.
\]
Since Lebesgue measure on $[0,1]$ is finite, $L^\infty([0,1];\mathbb R)$
is $1$-injective \cite[Theorem~3.4, p.~5]{Janson}. Thus $q_m^0$ extends
to a contraction $Q_m:Z\to L^\infty([0,1];\mathbb R)$, and
\[
 (Q_m I_n)(g)=(q_m^0 I_n)(g)=r_m^*(g)r_n
 \qquad(g\in L^1([0,1];\mathbb R)).
\]

On the complexification $X=Z+iZ$, define
\[
 q_m(z+iw)=Q_m(z)+iQ_m(w),\qquad
 i_n(f+ig)=I_n(f)+iI_n(g)
\]
for $z,w\in Z$ and real $f,g\in L^1$. By complex linearity,
\[
 (q_m i_n)(h)=r_m^*(h)r_n\qquad(h\in L^1([0,1])).
\]

We now choose the norm on $X$. For $x=z+iw$, first put
\[
 |x|_0=\sup_{\theta\in\mathbb R}\|\operatorname{Re}(e^{i\theta}x)\|_Z
 =\sup_\theta\|z\cos\theta-w\sin\theta\|_Z.
\]
This is a complex norm, since multiplication by a unimodular scalar
shifts the angle in the supremum and
\[
 \max\{\|z\|_Z,\|w\|_Z\}\le |x|_0\le\|z\|_Z+\|w\|_Z.
\]
Since the essential supremum commutes with a countable supremum, we may
use a countable dense set of angles to obtain
\[
 \begin{aligned}
 \|q_m(x)\|_\infty
 &=\sup_\theta\|\operatorname{Re}(e^{i\theta}q_m(x))\|_\infty\\
 &=\sup_\theta\|Q_m(\operatorname{Re}(e^{i\theta}x))\|_\infty
 \le |x|_0.
 \end{aligned}
\]
Thus $\beta(x)=\limsup_m\|q_m(x)\|_\infty$ is a seminorm with $\beta(x)\le |x|_0$.
To obtain the factor $\tfrac12$ in \eqref{relations}, set
\[
 \|x\|_X=\max\{|x|_0,2\beta(x)\}.
\]
We have $|x|_0\le\|x\|_X\le2|x|_0$ and
\[
 \|q_m(x)\|_\infty\le |x|_0\le\|x\|_X,\qquad
 \limsup_m\|q_m(x)\|_\infty=\beta(x)\le\tfrac12\|x\|_X.
\]

We show that $\beta$ vanishes on each $i_n(L^1)$. By Bessel's inequality,
\[
 \sum_m|r_m^*(g)|^2\le\|g\|_2^2\qquad(g\in L^2).
\]
Hence, for $f\in L^1$ and $g\in L^2$,
\[
 \limsup_m|r_m^*(f)|
 \le\|f-g\|_1+\limsup_m|r_m^*(g)|=\|f-g\|_1.
\]
Since $L^2$ is dense in $L^1$, it follows that
\[
 \beta(i_n(f))=\limsup_m\| (q_m i_n)(f)\|_\infty
 =\limsup_m|r_m^*(f)|=0.
\]
As $I_n$ is an isometry, we obtain
\[
 \begin{aligned}
 \|i_n(f)\|_X&=|i_n(f)|_0
 =\sup_\theta\|I_n(\operatorname{Re}(e^{i\theta}f))\|_Z\\
 &=\sup_\theta\|\operatorname{Re}(e^{i\theta}f)\|_1\le\|f\|_1.
 \end{aligned}
\]

As a real space, $X$ is isomorphic to $Z\oplus_2 Z$. Moreover, the map
$f\mapsto\operatorname{Re}f$ is an $\mathbb R$-linear isometry of $X^*$
onto the real dual of $X$, with inverse $g\mapsto [x\mapsto g(x)-ig(ix)]$.
Indeed, $|f(x)|=\sup_\theta\operatorname{Re}f(e^{i\theta}x)$.
Thus $X$ is complete and separable. Since cotype two is invariant under
isomorphisms and finite direct sums, both $X$ and $X^*$ have cotype two.

Let $J:Z\to X$ be the real inclusion and let $P:X\to Z$ be given by $P(z+iw)=z$.
Then $PJ=I_Z$, $\|J\|\le2$ and $\|P\|\le1$. For every compact set
$C\subset Z$ and every $R\in\F(X)$,
\[
 PRJ\in\F(Z),\qquad
 \sup_{z\in C}\|(PRJ)(z)-z\|_Z
 \le\sup_{x\in J(C)}\|R(x)-x\|_X.
\]
If $X$ had the AP, so would $Z$, a contradiction.

Finally, let $K\in\A(X)$ and choose $K_n\in\F(X)$ with $K_n\to K$ in norm.
Write $K(Jz)=A(z)+iB(z)$ for $z\in Z$. Then
\[
 PK_nJ\longrightarrow A,\qquad P(-iK_n)J\longrightarrow B
\]
in operator norm on $Z$. Both sequences consist of real finite-rank operators.
Hence $A,B\in\A(Z)=\Nuc(Z)$. Write
\[
 A(z)=\sum_j a_j(z)u_j,\qquad B(z)=\sum_j b_j(z)v_j,\qquad
 \sum_j\bigl(\|a_j\|\|u_j\|_Z+\|b_j\|\|v_j\|_Z\bigr)<\infty,
\]
where $a_j,b_j\in Z^*$ and $u_j,v_j\in Z$.

For $g\in Z^*$, let $\widetilde g(z+iw)=g(z)+ig(w)$. Then
$\widetilde g$ is complex linear and
\[
 |\widetilde g(x)|=\sup_\theta|g(\operatorname{Re}(e^{i\theta}x))|
 \le\|g\|\,|x|_0\le\|g\|\|x\|_X.
\]
By complex linearity of $K$, for $x=z+iw$ we have
\[
 K(x)=K(Jz)+iK(Jw)
 =\sum_j\widetilde a_j(x)u_j+\sum_j\widetilde b_j(x)(iv_j).
\]
Since $\|J\|\le2$,
\[
 \sum_j\bigl(\|\widetilde a_j\|\|u_j\|_X+\|\widetilde b_j\|\|iv_j\|_X\bigr)
 \le2\sum_j\bigl(\|a_j\|\|u_j\|_Z+\|b_j\|\|v_j\|_Z\bigr)<\infty.
\]
Thus $K$ is nuclear. The reverse inclusion holds on every Banach space.
\end{proof}

\begin{proof}[Proof of Theorem~\ref{sharp}]
Let $X$, $i_n$ and $q_m$ be as in Lemma~\ref{space}. We keep $X$ fixed
and, for $0<\rho<1$, set
\[
 p_n=\rho(1-\rho)^{n-1}\qquad(n\ge1).
\]
Then $p_1=\rho$, $p_n\downarrow0$ and $\sum_n p_n=1$.

Put $H=\ell_2(L^2([0,1]))$. Using the contractive inclusions
$L^\infty\subseteq L^2\subseteq L^1$, define, for $f=(f_n)\in H$ and $x\in X$,
\[
 U:H\to X,\quad U(f)=\sum_n\sqrt{p_n}\,i_n(f_n),\qquad
 V:X\to H,\quad V(x)=\bigl(\sqrt{p_m}\,q_m(x)\bigr)_m.
\]
The series defining $U(f)$ converges absolutely in $X$. Indeed, by
Cauchy--Schwarz,
\[
 \begin{aligned}
 \sum_n\sqrt{p_n}\,\|i_n(f_n)\|_X
 &\le\sum_n\sqrt{p_n}\,\|f_n\|_1
 \le\sum_n\sqrt{p_n}\,\|f_n\|_2\\
 &\le\Big(\sum_n p_n\Big)^{1/2}
      \Big(\sum_n\|f_n\|_2^2\Big)^{1/2}=\|f\|_H.
 \end{aligned}
\]
Similarly,
\[
 \|V(x)\|_H^2
 =\sum_m p_m\|q_m(x)\|_2^2
 \le\sum_m p_m\|q_m(x)\|_\infty^2
 \le\sum_m p_m\|x\|_X^2=\|x\|_X^2.
\]
Thus $U$ and $V$ are contractions. Set
\[
 T=UV\in\B(X),\qquad B=VU\in\B(H).
\]
In particular, $\|T\|\le1$.

We first diagonalize $B$. By the first identity in \eqref{relations},
the $k$th coordinate of $B(f)$ is
\[
 \begin{aligned}
 (B(f))_k
 &=\sqrt{p_k}\,q_k\bigl(U(f)\bigr)\\
 &=\sum_n\sqrt{p_np_k}\,(q_k i_n)(f_n)
 =\sum_n\sqrt{p_np_k}\,r_k^*(f_n)r_n.
 \end{aligned}
\]
Let $e_{n,m}$ have $r_m$ in coordinate $n$ and zero elsewhere. These vectors
form an orthonormal family in $H$. Put
\[
 M=\overline{\operatorname{span}}\{e_{n,m}:n,m\ge1\}.
\]
If $f\in M^\perp$, then $r_k^*(f_n)=\langle f,e_{n,k}\rangle=0$ for all
$n,k$. The formula above gives $B(f)=0$. On the other hand,
\[
 (B(e_{n,m}))_k
 =\sqrt{p_np_k}\,r_k^*(r_m)r_n
 =\sqrt{p_np_k}\,\delta_{km}r_n.
\]
Only coordinate $m$ is nonzero. Hence
\[
 B(e_{n,m})=\sqrt{p_np_m}\,e_{m,n}.
\]

In particular, $B(e_{n,n})=p_ne_{n,n}$. For $n<m$, the plane
$\operatorname{span}\{e_{n,m},e_{m,n}\}$ is invariant under $B$.
In the indicated basis the restriction of $B$ has matrix
\[
 \begin{pmatrix}
  0&\sqrt{p_np_m}\\
  \sqrt{p_np_m}&0
 \end{pmatrix}.
\]
Thus, with $v_{n,m}^{\pm}=(e_{n,m}\pm e_{m,n})/\sqrt2$, we have
\[
 B(v_{n,m}^{+})=\sqrt{p_np_m}\,v_{n,m}^{+},\qquad
 B(v_{n,m}^{-})=-\sqrt{p_np_m}\,v_{n,m}^{-}.
\]
Together with the $e_{n,n}$, these vectors form an orthonormal basis of $M$.
The corresponding eigenvalues are real and $B$ vanishes on $M^\perp$,
so $B$ is self-adjoint. It is also compact,
as $\sqrt{p_np_m}\to0$ when $\max\{n,m\}\to\infty$.

Each pair $n<m$ contributes two eigenvalues of modulus $\sqrt{p_np_m}$.
Counting all eigenvalues with multiplicity, we obtain, for $s>0$,
\[
 \begin{aligned}
 \sum_j|\lambda_j(B)|^s
 &=\sum_n p_n^s+2\sum_{n<m}(p_np_m)^{s/2}\\
 &=\Big(\sum_n p_n^{s/2}\Big)^2
 =\left(\frac{\rho^{s/2}}{1-(1-\rho)^{s/2}}\right)^2<\infty.
 \end{aligned}
\]
Taking $s=1$ gives $B\in\Sone(H)$, since $B$ is self-adjoint.
For $s=2$ we get
\[
 \tr(B^2)=\sum_j\lambda_j(B)^2
 =\|\lambda(B)\|_2^2=\Big(\sum_n p_n\Big)^2=1.
\]

Since $B\in\Sone(H)=\Nuc(H)$, the operator $T^2=UBV$ is nuclear
by the ideal property. Thus $\pi_X(T)^2=0$ and $T$ is Riesz.
By \cite[\S\,6.4.3.2, p.~396]{Pietsch}, $\lambda(UV)=\lambda(VU)$.
It follows that $T$ has infinitely many nonzero eigenvalues, all real, and
\[
 \lambda(T)\in\bigcap_{s>0}\ell_s,\qquad \|\lambda(T)\|_2=1.
\]
Since $p_1$ is an eigenvalue and $\sqrt{p_np_m}\le p_1$ for all $n,m$,
we also have $r(T)=p_1=\rho$.

We next prove that, for $S\in\B(X)$ with $W=VSU\in\Sone(H)$,
\begin{equation}\label{weighted}
 |\tr(W)|\le\sum_m p_m\|q_m S\|\le\|S\|.
\end{equation}
The second inequality will be strict for every nonzero compact $S$.
Only the first inequality requires $VSU$ to be trace class.

Let $\mathcal D_k$ be the dyadic partition of $[0,1]$ into intervals of
length $2^{-k}$, ignoring endpoints of measure zero.
Write $|J|$ for the length of $J$ and $\mathbf{1}_J$ for its indicator.
For $1\le m\le k$ and $J\in\mathcal D_k$, let $u_{m,J}$ have
$|J|^{-1/2}\mathbf{1}_J$ in coordinate $m$ and zero elsewhere.
These vectors form an orthonormal basis of the space $H_k$ of all
$(f_1,\ldots,f_k,0,\ldots)$ for which each $f_j$ is constant on every
$J\in\mathcal D_k$. Let $\Pi_k$ be the orthogonal projection onto $H_k$.

Only the $m$th coordinate of $W(u_{m,J})$ enters the diagonal term
$\langle W(u_{m,J}),u_{m,J}\rangle$. We have
\[
 \begin{aligned}
 U(u_{m,J})&=\frac{\sqrt{p_m}}{\sqrt{|J|}}\,i_m(\mathbf{1}_J),\\
 (W(u_{m,J}))_m
 &=\sqrt{p_m}\,(q_m S)\bigl(U(u_{m,J})\bigr)
 =\frac{p_m}{\sqrt{|J|}}\,(q_m S i_m)(\mathbf{1}_J).
 \end{aligned}
\]
Since $\|i_m(\mathbf{1}_J)\|_X\le\|\mathbf{1}_J\|_1=|J|$, it follows that
\[
 \begin{aligned}
 |\langle W(u_{m,J}),u_{m,J}\rangle|
 &=\frac{p_m}{|J|}
   \left|\int_J[(q_m S i_m)(\mathbf{1}_J)](t)\,dt\right|\\
 &\le p_m\|(q_m S i_m)(\mathbf{1}_J)\|_\infty\\
 &\le p_m\|q_m S\|\|i_m(\mathbf{1}_J)\|_X
 \le p_m|J|\,\|q_m S\|.
 \end{aligned}
\]
Summing over this basis of $H_k$ gives
\[
 \begin{aligned}
 |\tr(\Pi_kW\Pi_k)|
 &\le\sum_{m=1}^k\sum_{J\in\mathcal D_k}
 |\langle W(u_{m,J}),u_{m,J}\rangle|\\
 &\le\sum_{m=1}^k p_m\|q_m S\|\sum_{J\in\mathcal D_k}|J|
 =\sum_{m=1}^k p_m\|q_m S\|.
 \end{aligned}
\]

Each interval in $\mathcal D_k$ is the union of two intervals in
$\mathcal D_{k+1}$, so $H_k\subseteq H_{k+1}$. The union is dense in $H$
by the density of dyadic step functions in $L^2([0,1])$.
Choose an orthonormal basis $(w_j)$ of $H$ such that the first $\dim H_k$
vectors span $H_k$ for every $k$. Since $W$ is trace class,
\[
 \tr(\Pi_kW\Pi_k)=\sum_{j=1}^{\dim H_k}\langle W(w_j),w_j\rangle
 \longrightarrow\tr(W).
\]
Passing to the limit and using $\|q_m\|\le1$, we obtain
\[
 |\tr(W)|\le\sum_{m\ge1}p_m\|q_m S\|
 \le\Big(\sum_{m\ge1}p_m\Big)\|S\|=\|S\|.
\]

Suppose now that $S$ is compact and nonzero. To pass from the pointwise
estimate in \eqref{relations} to an estimate for $\|q_m S\|$, fix $\delta>0$
and choose a finite $\delta$-net $\{y_1,\ldots,y_{N_0}\}$ in
$\overline{S(B_X)}$, where $B_X$ is the closed unit ball of $X$.
For each $x\in B_X$, choose $i$ with $\|S(x)-y_i\|_X<\delta$.
Then
\[
 \|(q_m S)(x)\|_\infty
 \le\|q_m(S(x)-y_i)\|_\infty+\|q_m(y_i)\|_\infty
 \le\delta+\max_{1\le i\le N_0}\|q_m(y_i)\|_\infty.
\]
The same finite set works for all $x\in B_X$. Hence
\[
 \|q_m S\|\le\delta+\max_{1\le i\le N_0}\|q_m(y_i)\|_\infty.
\]
By \eqref{relations} and the finiteness of the net,
\[
 \begin{aligned}
 \limsup_m\|q_m S\|
 &\le\delta+\max_{1\le i\le N_0}\limsup_m\|q_m(y_i)\|_\infty\\
 &\le\delta+\tfrac12\max_{1\le i\le N_0}\|y_i\|_X
 \le\delta+\tfrac12\|S\|.
 \end{aligned}
\]
Letting $\delta\downarrow0$ gives $\limsup_m\|q_m S\|\le\tfrac12\|S\|$.
Since $S\ne0$, we can choose $N$ such that
$\|q_m S\|\le\tfrac34\|S\|$ for all $m\ge N$. Since $\sum_{m\ge N}p_m=(1-\rho)^{N-1}>0$, we get
\[
 \begin{aligned}
 \sum_m p_m\|q_m S\|
 &\le\sum_{m<N}p_m\|S\|+\tfrac34\sum_{m\ge N}p_m\|S\|\\
 &=\left(1-\tfrac14\sum_{m\ge N}p_m\right)\|S\|<\|S\|.
 \end{aligned}
\]

For $S=T$, we have $VTU=(VU)^2=B^2\in\Sone(H)$. Thus \eqref{weighted} gives
\[
 1=\tr(B^2)=|\tr(VTU)|\le\|T\|\le1.
\]
It follows that $\|T\|=1$. If $T$ were compact, the strict inequality
just proved would give $|\tr(VTU)|<1$. Thus $T$ is noncompact.

Finally, suppose that
\[
 K\in\A(X),\qquad T-K\in\Q(X),\qquad \lambda(K)=\lambda(T).
\]
By Lemma~\ref{space}, $K$ is nuclear, so $VKU\in\Sone(H)$.
Since $VU=B\in\Stwo(H)$ and $UV-K=T-K$ is quasinilpotent,
Lemma~\ref{trace} gives
\[
 2\tr(VKU)=\tr(B^2)+\sum_j\lambda_j(K)^2.
\]
The eigenvalues of $T$ are real. Hence
\[
 \sum_j\lambda_j(K)^2=\sum_j\lambda_j(T)^2
 =\sum_j|\lambda_j(T)|^2=1.
\]
As $\tr(B^2)=1$, we get $\tr(VKU)=1$. In particular, $K\ne0$.
Applying the strict inequality to the compact operator $K$ yields
\[
 1=|\tr(VKU)|<\|K\|.
\]
On the other hand, for every $\eps>0$, Theorem~\ref{west} gives
$K_\eps\in\A(X)$ with $T-K_\eps\in\Q(X)$, $\lambda(K_\eps)=\lambda(T)$ and
\[
 1<\|K_\eps\|\le\|\lambda(T)\|_2+\eps=1+\eps.
\]
Thus $d_\lambda(T)=1$ and the infimum is not attained.
\end{proof}

\newpage
\noindent\emph{Remark.} For $2<p<\infty$, the operators in Theorem~\ref{sharp} satisfy
\[
  \|\lambda(T)\|_p^p\le r(T)^{p-2}\|\lambda(T)\|_2^2=\rho^{p-2}.
\]
Since $d_\lambda(T)=1$, letting $\rho\downarrow0$ rules out a bound of the
form $d_\lambda(T)\le C_p\|\lambda(T)\|_p$ even on this fixed space.

\medskip
\noindent\textbf{Acknowledgements.}
The authors used OpenAI's ChatGPT to help develop the mathematical arguments
and edit the manuscript. They take full responsibility for its content.

\end{document}